\documentclass[a4paper,12pt]{article}
\usepackage{amssymb}
\usepackage{amsthm}
\usepackage{tikz,url}
\usepackage{tikz,pgfplots}
\usetikzlibrary{decorations.markings}
\usepackage{amsmath,amssymb}
\usepackage{todonotes}
\usepackage{subcaption}

\usepackage{color}
\usepackage{graphicx}
\usepackage{placeins,caption}

\usetikzlibrary{calc}

\usepackage[top=3cm,bottom=3cm,left=2.8cm,right=2.8cm]{geometry}
	\newtheorem{theorem}{Theorem}[section]
	\newtheorem{lemma}[theorem]{Lemma}
	\newtheorem{corollary}[theorem]{Corollary}

	\newtheorem{conjecture}[theorem]{Conjecture}

	\theoremstyle{definition}

	\newtheorem{definition}[theorem]{Definition}

\newcommand{\address}[1]{#1}

	\tikzset{middlearrow/.style={
			decoration={markings,
				mark= at position 0.75 with {\arrow[scale=2]{#1}} ,
			},
			postaction={decorate}
		}
	}

	\tikzset{midarrow/.style={
			decoration={markings,
				mark= at position 0.75 with {\arrow[scale=2]{#1}} ,
			},
			postaction={decorate}
		}
	}

\begin{document}
	
		\title{Regularity and connectivity of networks with small excess}

\author{James Tuite $^{a,b,c}$ \\ \texttt{\footnotesize james.t.tuite@open.ac.uk}
  }

\maketitle	

\address{
\noindent
$^a$  School of Mathematics and Statistics, Open University, Milton Keynes, UK\\
    $b$ Department of Informatics and Statistics, Klaip\.{e}da University, Lithuania\\
  $^c$ Faculty of Mathematics and Informatics, Vilnius University, Lithuania\\  
}

\begin{abstract}
 A mixed graph is $k$-geodetic if there is at most one non-backtracking $u,v$-walk of length $\leq k$ for any pair $u,v$ of vertices. The order of a $k$-geodetic mixed graph with minimum undirected degree $r$ and minimum directed out-degree $z$ is bounded below by the mixed Moore bound $M(r,z,k)$. Such a graph with order $M(r,z,k)+\epsilon $ is said to have excess $\epsilon $. Mixed graphs with excess zero or one have been studied extensively. In this paper we consider the question of the regularity of mixed graphs with excess two or more when $k = 2$. We show that a natural measure of the irregularity can assume at most seven different values when the excess is two, and give a sufficient condition for regularity when the excess is not too large.
\end{abstract}

\noindent
{\bf Keywords:} Digraph, $k$-geodetic, degree/geodecity problem, diregularity, cage, connectivity

\medskip\noindent
{\bf AMS Subj.\ Class.\ (2020)}: 05C12, 05C20, 05C35

\section{Introduction}

A \emph{mixed graph} $G$ consists of a collection $V(G)$ of vertices, a set of undirected edges $E(G)$ and a set of directed arcs $A(G)$. We write $u \sim v$ if there is an undirected edge between vertices $u$ and $v$ and $u \rightarrow v$ if there is a directed arc from $u$ to $v$. If $E(G)$ is empty, then $G$ is a \emph{directed graph} or \emph{digraph}. We do not allow loops or parallel arcs. In a mixed graph we do not admit digons $u \rightarrow v \rightarrow u$, since we interpret this as an undirected edge, but we do allow digons in a digraph.

We define the \emph{directed out-neighbourhood} of a vertex $u$ by $Z^+(u) = \{ v \in V(G): u \rightarrow v \} $, the \emph{directed in-neighbourhood} by $Z^-(u) = \{ v \in V(G): v \rightarrow u\} $ and the \emph{undirected neighbourhood} by $U(u) = \{ v \in V(G): u \sim v\} $. We also set $N^+(u) = U(u) \cup Z^+(u)$ and $N^-(u) = U(u) \cup Z^-(u)$. The undirected degree of $u$ is $d(u) = |U(u)|$, the directed out-degree is $d^+(u) = |Z^+(u)|$ and the directed in-degree is $d^-(u) = |Z^-(u)|$.  The mixed graph is \emph{out-regular} if there exist $r$ and $z$ such that $d(u) = r, d^+(u) = z$ for all $u \in V(G)$ and is \emph{totally regular} if $d(u) = r, d^+(u) = d^-(u) = z$ for all $u \in V(G)$ (or \emph{diregular} if $G$ is a digraph). 

A \emph{mixed walk} of length $\ell $ in $G$ is a sequence $u_0,u_1,\ldots ,u_{\ell }$ such that $u_i \sim u_{i+1}$ or $u_i \rightarrow u_{i+1}$ for $0 \leq i < \ell $. The walk is \emph{non-backtracking} if it does not contain a subsequence of the form $u \sim v \sim u$. The \emph{distance} $d(u,v)$ is the length of a shortest walk from $u$ to $v$ in $G$; note that any shortest walk is non-backtracking. The \emph{diameter} is $\max \{ d(u,v):u,v \in V(G)\} $. For any vertex $u$ of $G$, we set $N^t(u) = \{ v \in V(G): d(u,v) = t\} $ and $N^{-t}(u) = \{ v \in V(G):d(v,u) = t\}$ (in particular, $N^+(u) = N^1(u)$ and $N^-(u) = N^{-1}(u)$). We also write $T_{-2}(u) = \{ u\} \cup N^- (u) \cup N^{-2}(u)$. 

The degree/girth problem for undirected graphs asks for the smallest graphs of given degree $d$ and girth $g$. If $g = 2k+1$ is odd, then all vertices in the Moore tree of depth $k$ must be distinct, which yields a lower bound on the order of such graphs called the \emph{Moore bound} (see the survey~\cite{Cage} for more information). The article~\cite{Sil} introduced a generalisation of this problem to digraphs called the \emph{degree/geodecity problem}, which was later generalised further to mixed graphs in~\cite{networks}. 

For $k \geq 2$, a mixed graph is $k$-geodetic if for any pair $u,v \in V(G)$ there is at most one non-backtracking $u,v$-walk with length $\leq k$ (note that this includes the trivial walk of length $0$), with an obvious adaption of this definition for digraphs. The degree/geodecity problem asks for the order of a smallest $k$-geodetic graph with minimum undirected degree $r$ and minimum directed out-degree $z$. 

Since for any fixed root vertex $u$ of a $k$-geodetic graph all non-backtracking walks from $u$ with length $\leq k$ have distinct endpoints, counting the vertices in a breadth-first search tree of depth $k$ rooted at $u$ yields a lower bound $M(r,z,k)$ called the \emph{mixed Moore bound}, see~\cite{mixedMoore}. For $k = 2$, the bound is $M(r,z,2) = (r+z)^2+z+1$. In the directed case, the lower bound for a $k$-geodetic digraph with minimum out-degree $d$ is the \emph{directed Moore bound} $M(d,k) = 1+d+d^2+\ldots +d^k$. We say that a graph with order $\epsilon $ greater than the corresponding Moore bound has \emph{excess} $\epsilon $. A smallest $k$-geodetic graph with given degree parameters is a \emph{geodetic cage}. For each $u \in V(G)$, the set of vertices with $d(u,v) > k$ is called the \emph{outlier set}, denoted $O(u)$ (note that if the graph is out-regular all outlier sets will contain exactly $\epsilon $ vertices). We call a $k$-geodetic graph with minimum undirected degree $r$, minimum directed out-degree $z$ and order $M(r,z,k)+\epsilon $ an \emph{$(r,z,k;+\epsilon )$-graph} (in the directed case, a $k$-geodetic digraph with minimum out-degree $d$ and order $M(d,k)+\epsilon $ is a \emph{$(d,k;+\epsilon )$-digraph}.  

It is possible to achieve the Moore bound in a non-trivial way only if $k = 2$ and the graph is a true mixed graph, with strong conditions on the degree parameters $r,z$, but infinitely many open cases remain~\cite{Bos,BriTou,Nguyen}. The natural next step is to consider graphs with excess one. A series of papers~\cite{excessone,MilMirSil,Sil,Tuiexcessone} eventually showed that there are no non-trivial digraphs with excess one. Digraphs with degree two and larger excess were treated in~\cite{degree2nondiregular,degree2excess3,degree2diregular}. For the mixed problem, it was shown in~\cite{TuiErs} that $(r,z,k;+1)$-graphs are totally regular, and one such graph with $r = 2, z = 1$ was constructed. A strong bound on the order was derived in~\cite{networks} which showed that any excess one mixed graph must have $k = 2$, and the classification of such graphs was finally completed in~\cite{newpaper}, which showed that the excess one graph from~\cite{TuiErs} is unique. It is notable that all known geodetic cages are totally regular or diregular~\cite{networks}, but it is unknown if this holds in general. 

In this paper we consider the regularity of mixed graphs with excess two or more. The irregularity will be quantified using a measure we call `deficiency' that was used in the previous paper~\cite{networks}. This measure is essentially the same as the \emph{excess} discussed in~\cite{Alspach} (not to be confused with the use of the word `excess' in this paper) and the \emph{degree deviation} from~\cite{Nikiforov}. In Section~\ref{sec:connectivity} we discuss the connectivity of directed geodetic cages. Section~\ref{General results} bounds the irregularity of mixed graphs with excess two, and more details on the structure of such graphs with high irregularity are given in Section~\ref{sec:high irr}. Finally, in Section~\ref{sec:mixed} we derive a bound on the deficiency of $(r,z,2;+\epsilon )$-graphs and derive a sufficient condition for total regularity.

\section{Connectivity of geodetic cages}\label{sec:connectivity}

The connectivity of cages in the undirected degree/girth problem has been widely studied (see~\cite{Cage} for more details). For example, in~\cite{Fu} the authors proved that all undirected cages are 2-connected, and conjectured that for degree $d$ they are $d$-connected. In this section we commence the study of the connectivity of directed geodetic cages. With any digraph $G$ we associate the underlying undirected graph $\tilde{G}$ formed by removing the orientation from each of the edges of $G$. Then we say that $G$ is \emph{weakly connected} if $\tilde{G}$ is connected and \emph{weakly $t$-connected} if $\tilde{G}$ is $t$-connected. If $G$ is not weakly connected, then the subdigraphs corresponding to the components of $\tilde{G}$ are the \emph{weak components} of $G$. 

The digraph $G$ is \emph{strongly connected} if there is a $u,v$-walk for any $u,v \in V(G)$. We can form an equivalence relation on $V(G)$ by setting $u \equiv v$ when there are directed walks in $G$ from $u$ to $v$ and from $v$ to $u$. The equivalence classes under this relation are the \emph{strong components} of $G$. If $G$ has just one strong component, then $G$ is \emph{strongly connected}. For any digraph $G$ with strong components $W_1,\dots W_t$, the \emph{condensation} $G^*$ of $G$ is the digraph with vertex set $\{ W_1,\dots ,W_t\} $ and with an arc $W_i \rightarrow W_j$, $1 \leq i < j \leq t$, if and only if there is an arc from $W_i$ to $W_j$ in $G$. It is easily seen that $G^*$ is an acyclic digraph.

The vertex connectivity $\kappa (G)$ of a digraph $G$ is the smallest number of vertices in a set $F \subseteq V(G)$ such that $G-F$ is not strongly connected, and the arc-connectivity is the smallest number of arcs in a subset $F' \subseteq A(G)$ such that $G-F'$ is not strongly connected. For any digraph we have $\kappa (G) \leq \lambda (G) \leq \delta (G)$, where $\delta (G)$ is the smaller of the minimum out-degree and minimum in-degree. A digraph is \emph{maximally connected} if $\kappa (G) = \lambda (G) = \delta (G)$ and \emph{maximally arc-connected} if $\lambda (G) = \delta (G)$. 

It is trivial to note that any $(d,k)$-geodetic cage $G$ is at least weakly connected. Otherwise, if $W$ is any weak component of $G$, then $W$ would also be $k$-geodetic with minimum out-degree at least $d$ (and by removing some arcs if necessary $W$ can be made to have minimum out-degree exactly $d$), but with order smaller than $G$, a contradiction.

\begin{theorem}\label{thm:geodetic cages are strong}
   All directed geodetic cages are strongly connected. 
\end{theorem}
\begin{proof}
Let $G$ be a $(d,k)$-geodetic cage and suppose that $G$ is not strongly connected. Let $P$ be a longest path in the condensation $G^*$ and let $W_t$ be the terminal vertex of $P$. The vertices in the strong component $W_t$ have arcs only to other
vertices in $W_t$, so the subdigraph induced by $W_t$ is $k$-geodetic with minimum out-degree at least $d$. However $W_t$ has order smaller than $G$, a contradiction.
\end{proof} 

\begin{theorem}
    For $d,k \geq 2$, all geodetic cages are $2$-weakly-connected.
\end{theorem}
\begin{proof}
Suppose that a $(d,k)$-geodetic cage $G$ is such that the undirected graph $\tilde{G}$ has a cutvertex $u$. Let $W$ be a smallest component of $G-u$. In $G$, define $X = W \cap N^-(u)$ and $Y = W \cap N^+(u)$. As $G$ is strongly connected, both $X$ and $Y$ are non-empty. Let $W'$ be a copy of $W$, with $X'$ corresponding to $X$ and $Y'$ to $Y$, and let $H$ be the digraph formed from $W \dot \cup W'$ by adding an arc from each vertex of $X$ to $Y'$ and from each vertex of $X'$ to $Y$. Then $H$ will be a $k$-geodetic digraph with minimum degree $d$, but smaller order than $G$, a contradiction.
\end{proof}

Since it is unknown if all geodetic cages are diregular, it could be that for some pair $d,k$ all $(d,k)$-geodetic cages are non-diregular. We therefore define a $(d,k)$-balanced geodetic cage to be a smallest diregular $k$-geodetic digraph with degree $d$; the permutation digraphs defined in~\cite{BruFioFio} give an upper bound of $(d+k)(d+k-1)\dots(d+1)$ for the order of such digraphs. As above, it follows that all balanced geodetic cages are strongly connected, as a diregular digraph is strongly connected if and only if it is weakly connected~\cite{Godsil}.

\begin{theorem}\label{thm:max connected}
    All balanced geodetic cages are maximally connected for sufficiently large degree $d$. 
\end{theorem}
\begin{proof}
    It follows from Theorem 2.5 of~\cite{Balbuena} that a $(d,k)$-balanced geodetic cage is maximally connected if its order is at most $2M(d,k)-d$. The upper bound $(d+k)(d+k-1)\dots(d+1)$ on the order of a balanced cage has leading term $d^k$, whereas $2M(d,k)-d$ has leading term $2d^k$, so for sufficiently large $d$ this condition will be satisfied.
\end{proof}

Finding the largest $d$ such that $(d+k)\dots (d+1) = 2M(d,k)-d$ yields the following information for small $k$.

\begin{corollary}
A $(d,k)$-balanced geodetic cage is maximally connected if 
\begin{itemize}
    \item $k = 2$ and $d \geq 1$,
    \item $k = 3$ and $d \geq 6$,
    \item $k = 4$ and $d \geq 12$, and
    \item $k = 5$ and $d \geq 19$.
\end{itemize} 
\end{corollary}
 
It also follows from Theorem 2.2 of~\cite{Balbuena} that if the diameter of a balanced geodetic cage $G$ is at most $2k-1$, then $G$ is maximally connected, and if the diameter is at most $2k$, then $G$ is maximally arc-connected. Therefore the following weak conjecture would imply that all balanced cages are maximally connected.

\begin{conjecture}
    The diameter of a $(d,k)$-balanced geodetic cage is at most $2k-1$.
\end{conjecture}

\section{Bounding the irregularity for excess two}\label{General results}

In this section we begin our analysis of non-diregular digraphs and non-totally regular mixed graphs. We keep our discussion general, so that all results apply both to pure mixed graphs and directed graphs, so we let $G$ stand for a $2$-geodetic mixed graph with excess two, minimum undirected degree $r$ and minimum directed out-degree $z$, but allow the possibility that $r = 0$, and $z$ will play the role of $d$ from the previous sections in this case. However, if $r > 0$, then we require that $z > 0$.

First we introduce some notation that will apply for any excess. We define the two sets of irregular vertices as follows.

\begin{definition}
    \[ S = \{ v \in V(G):d^-(v) < z\} \text{ and } S' = \{ v' \in V(G): d^-(v') > z\} .\] 
\end{definition}

Note that if the excess of $G$ is large, the subgraph of $G$ induced by the undirected edges may not be regular; however, this will in practice not require us to introduce notation for vertices incident with $r+1$ or more undirected edges. We will use the following measure of the irregularity of vertices.

\begin{definition}
The \emph{deficiency} $\sigma ^-(v)$ of a vertex $v \in S$ is $\sigma ^-(v) = z-d^-(v)$ and the \emph{surplus} $\sigma ^+(v')$ of a vertex $v' \in S'$ is $d^-(v')-z$. 
\end{definition}

For the remainder of this section we focus on the case of excess two. It follows from the results of~\cite{networks} that for $r,z,k \geq 2$ a totally regular $(r,z,k;+2)$-graph must have $k \leq 3$ and if $k = 3$, then $r \leq 2$. Using the weaker bound from~\cite{networks} for graphs that are not assumed to be totally regular, and utilising the parity of the graph, then we see that a non-totally regular $(r,z,k;+2)$-graph could exist for $k = 2$, for $k = 3$ if $rz \leq 4r+6z$, or for $k = 4$ for the five pairs \[ (r,z) = (1,2),(1,4),(2,1),(2,2),(4,1), \] but not for $k \geq 5$ (technically, for $k = 5$ the pair $(r,z) = (1,1)$ is allowed by the bound, but the search ruled out the existence of such a graph). We analyse the case $k = 2$. Hence $G$ is a non-totally regular $(r,z,2;+2)$-graph and has order $M(r,z,2)+2 = (r+z)^2+z+3$ (in particular, if $r = 0$, the order of $G$ is $z^2+z+3$).  

Since the $(2,2;+2)$-digraphs are diregular~\cite{degree2nondiregular} and there are no $(3,2;+2)$-digraphs (see~\cite{networks}), we can assume that when $r = 0$, the directed degree satisfies $z \geq 4$. We are also not interested in cases when a graph with excess two would not be a geodetic cage. In particular, as there is a mixed Moore graph for $r = 1$ and any $z \geq 1$, and the geodetic cage for $r = 2, z = 1$ has excess one, we can always assume that $r+z \geq 4$.

We first note that $G$ is at least out-regular.

\begin{lemma}\label{lem:outreg}
$G$ is out-regular and $\sum _{v \in S}\sigma ^-(v) = \sum _{v' \in S'}\sigma ^+(v')$. 
\end{lemma}
\begin{proof}
    If any vertex $u$ of $G$ had $d^+(u) \geq z+1$ or $d(u) \geq r+1$, then the order of $G$ would be at least $M(r,z,2)+(r+z-1) \geq M(r,z,2)+3$, as we are assuming that $r+z \geq 4$. Hence for excess $\epsilon = 2$, $G$ is out-regular. In particular, every vertex of $G$ must have directed out-degree $z$, and it follows that the sum of the deficiencies of the vertices in $S$ equals the sum of the surpluses of the vertices in $S'$.
\end{proof}

It follows from Lemma~\ref{lem:outreg} that for each vertex $u$ of $G$ there are exactly two vertices of $G$ that cannot be reached from $u$ by mixed paths of length at most two. We call these two vertices the \emph{outliers} of $u$ and denote the \emph{outlier set} of $u$ by $O(u)$. The \emph{inverse outlier set} of a vertex $u$ is defined by $O^-(u) = \{ w \in V(G):u \in O(w)\} $. We set $W(u) = |O^-(u)|$, i.e. $W(u)$ is the number of vertices of $G$ for which $u$ is an outlier. Note that a vertex of $G$ could be the outlier of many more than two vertices. If a vertex $u$ belongs to at least one outlier set, we say that $u$ is an \emph{outlier}.

Lemma~\ref{lem:outreg} also allows us to define a global measure of the irregularity of $G$ and irregularity of vertex subsets.

\begin{definition}
The \emph{irregularity} of $G$ is \[ \sigma (G)= \sum _{v \in S}\sigma ^-(v) = \sum _{v' \in S'}\sigma ^+(v').\] If $U \subseteq V(G)$ is a set of vertices of $G$, then we set \[ \sigma ^-(U) = \sum _{v \in U \cap S}\sigma ^-(v) \text{ and } \sigma ^+(U) = \sum _{v' \in U \cap S'}\sigma ^+(v').\]

For any vertex $u$ of $G$ we set $\psi ^-(u) = \sigma ^-(N^-(u))$ and $\psi ^+(u) = \sigma ^+(N^-(u))$. 
\end{definition}

We now proceed to prove our main result that the irregularity of $G$ can assume at most seven different values. To this end, we must bound the irregularity of $G$. We begin by noting that the deficiency or surplus of any vertex of $G$ is bounded.

\begin{lemma}\label{in-degree zero banned}
    Every vertex $v$ of $S$ has $\sigma ^-(v)\leq z$, and if $r = 0$, then $\sigma ^-(v) \leq z-1$, i.e. no vertex of $S$ has directed in-degree zero if $G$ is a digraph. 
\end{lemma}
\begin{proof}
The upper bound $\sigma ^-(v) \leq z$ for a mixed graph is trivial, so suppose that $r = 0$. If $v \in S$ had $d^-(v) = 0$, then we could delete $v$ from $G$ without affecting 2-geodecity or the minimum out-degree to give a $(z,2;+1)$-digraph. However, we know that no such digraph exists by the results of \cite{MilMirSil,Sil,Tuiexcessone}. 
\end{proof}

\begin{lemma}\label{lem:surplus at  most two}
Each vertex in $S'$ has surplus at most two. For any vertex $u \in V(G)$ and any $v' \in S'$, $v'$ is an out-neighbour of at least $\sigma ^+(v')$ vertices of $O(u)$.
\end{lemma}
\begin{proof}
    Let $v' \in S'$ and consider the Moore tree of depth two rooted at $u$. Each branch of the tree can contain at most one directed in-neighbour of $v'$ by 2-geodecity. Hence, considering all the possible positions of $v'$ in the tree, we see that the tree contains at most $r+z$ vertices of $N^-(v')$. As two further in-neighbours of $v'$ can lie in $O(u)$, it follows that $d^-(v') \leq z+2$ and at least $\sigma ^+(v')$ members of $O(u)$ are in-neighbours of $v'$.
\end{proof}

We can thus partition $S'$ into two sets, $S_1' = \{ v' \in V(G):d^-(v') = z+1\} $ and $S_2' = \{ v' \in V(G):d^-(v') = z+2\} $. 
\begin{corollary}
\[ |S'| \leq \sigma (G)= |S_1'|+2|S_2'| \leq 2|S'|.\]
\end{corollary}

\begin{lemma}\label{v is an outlier of ONs}
For any vertex $u$ of $G$, each vertex $v \in S$ is the outlier of at least $\sigma ^-(v)$ vertices of $N^+(u)$. 
\end{lemma}
\begin{proof}
    Suppose that $u \not \in N^-(v)$. Then by 2-geodecity at least $\sigma ^-(v)$ branches of the Moore tree rooted at $u$ do not contain in-neighbours of $v$, so that $v$ is an outlier of at least $\sigma ^-(v)$ vertices of $N^+(u)$. The case $u \rightarrow v$ is similar.
\end{proof}

Lemmas~\ref{lem:surplus at  most two} and~\ref{v is an outlier of ONs} can be expressed as the multiset relations
\begin{equation}\label{eqn:S,S'}
    \tilde{S} \subseteq O(N^+(u)), \tilde{S'} \subseteq N^+(O(u)),
\end{equation} 
where for any subset $X \subseteq V(G)$ we set $N^+(X) = \bigcup _{x \in X}N^+(x)$ and $O(X) = \bigcup _{x \in X}O(x)$ as multisets, $\tilde{S}$ is the multiset in which each $v \in S$ appears with multiplicity $\sigma ^-(v)$, and $\tilde{S'}$ is the multiset with each $v' \in S'$ appearing with multiplicity $\sigma ^+(v')$.

Now we can derive an upper bound on the irregularity of $G$.

\begin{corollary}\label{cor:sigma leq 2d}
The irregularity satisfies \[ \sigma (G)\leq 2(r+z).\]
\end{corollary}
\begin{proof}
Fix $u \in V(G)$. By Lemma \ref{v is an outlier of ONs}, each $v \in S$ is an outlier of at least $\sigma ^-(v)$ vertices of $N^+(u)$. As there are $r+z$ vertices in $N^+(u)$, each of which has two outliers, when we sum over the deficiencies of all vertices in $S$ we obtain $\sigma (G)\leq 2(r+z)$.
\end{proof}

Now we give a lower bound on the irregularity of $G$.

\begin{lemma}\label{S_2' empty}
For each $v' \in S_2'$, $\psi ^-(v') = 2(r+z)$ and $\psi ^+(v') = 0$. If $\sigma (G)< 2(r+z)$, then $S_2' = \emptyset $ and $\sigma (G) = |S'|$.
\end{lemma}
\begin{proof}
    Suppose that $S_2' \not = \emptyset $ and let $v' \in S_2'$. Consider all of the vertices that can reach $v'$ by mixed paths of length at most two. As $d^-(v') = z+2$, there are two extra branches in $T_{-2}(v')$, which contribute $2(r+z+1)$ extra vertices. However, there may be vertices of $S$ in $N^-(v')$, which account for $\psi ^-(v') \leq \sigma (G)$ missing vertices in $N^{-2}(v')$. As all the vertices in $T_{-2}(v')$ are distinct, the order of $G$ is at least 
    \[ n = M(r,z,2)+2 \geq M(r,z,2)+2(r+z+1)-\psi ^-(v')+\psi ^+(v'),  \]
    and rearranging we obtain $2(r+z) \geq \sigma (G)\geq \psi ^-(v')-\psi ^+(v') \geq 2(r+z)$, so that $\psi ^-(v') = 2(r+z),\psi ^+(v') = 0$. Hence if $\sigma (G)< 2(r+z)$, then $S_2' = \emptyset $ and each vertex in $S' = S_1'$ contributes one to the irregularity of $G$.
\end{proof}

\begin{lemma}\label{sigma geq d-1}
 Each vertex $v' \in S'$ has $\psi ^-(v') \geq r+z-1$. In particular, $\sigma (G)\geq r+z-1$. If $\sigma (G) = r+z-1$, then $S \subseteq N^-(v')$ for all $v' \in S'$. If $\psi ^-(v') = r+z-1$, then $v'$ is not an outlier.
\end{lemma}
\begin{proof}
Let $v' \in S'$. If $v' \in S_2'$, then by Lemma~\ref{S_2' empty} we have $\psi ^-(v') = 2(r+z) > r+z-1$, so we can assume that $v' \in S_1'$ and $d^-(v') = z+1$. Thus, counting the vertices of $T_{-2}(v')$,
\[ n = M(r,z,2)+2 \geq M(r,z,2)+(r+z+1)-\psi ^-(v') \]
and, rearranging, we obtain $\sigma (G)\geq \psi ^-(v') \geq r+z-1$. If $\psi ^-(v') = r+z-1$, then we have equality in the above bound and so $v'$ is not an outlier.
\end{proof}

\begin{corollary}\label{cor:S' independent}
If $\sigma (G)\leq 2(r+z)-2$, then $S'$ is an independent set. If $\sigma (G)= 2(r+z)-1$ and $v_2' \in N^-(v_1')$, where $v_1',v_2' \in S'$, then $\psi ^-(v_1') = r+z$ and $\psi ^-(v_2') = r+z-1$. 
\end{corollary}
\begin{proof}
Suppose that $v_2' \in N^-(v_1')$, where $v_1',v_2' \in S'$. Counting vertices that can reach $v_1'$ by mixed paths of length $\leq 2$ and taking into account the extra directed in-neighbour of $v_2'$, we obtain $n = M(r,z,2)+2 \geq M(r,z,2)+(r+z+2)-\psi ^-(v_1')$. Rearranging, $\psi ^-(v_1') \geq r+z$. By Lemma~\ref{sigma geq d-1}, $\psi ^-(v_2') \geq r+z-1$. As $N^-(v_1')$ and $N^-(v_2')$ are disjoint, we obtain $\sigma (G) \geq 2(r+z)-1$, and if $\sigma (G) = 2(r+z)-1$ we have exactly $\psi ^-(v_1') = r+z$ and $\psi ^-(v_2') = r+z-1$.
\end{proof}

\begin{corollary}\label{no v' is an outlier}
For $r+z+1 \leq \sigma (G)\leq 2(r+z)-2$ or $\sigma (G)= r+z-1$, no vertex of $S'$ is an outlier. If $\sigma (G) = r+z$, then a vertex of $S'$ can be the outlier of at most one vertex.
\end{corollary}
\begin{proof}
Suppose that a vertex $v' \in S'$ is an outlier of a vertex $u$ of $G$. Let $O(u) = \{ v',x\} $. Then by Lemma~\ref{lem:surplus at  most two} each vertex of $S'$ belongs to at least one of $N^+(v')$ or $N^+(x)$. By Corollary~\ref{cor:S' independent}, no vertex of $S'$ belongs to $N^+(v')$, so $S' \subseteq N^+(x)$, and it follows that $\sigma (G)\leq r+z$. As $S'$ is independent, we have exactly 
\[ M(r,z,2)+2 = M(r,z,2) + (r+z+1)+W(v')-\psi ^-(v').\]
Hence $1 = W(v')+r+z-\psi ^-(v')$. Thus by Lemma~\ref{sigma geq d-1} either $\psi ^-(v') = r+z-1$ and $W(v') = 0$, or else $\psi ^-(v') = r+z$ and $W(v') = 1$.
\end{proof}

\begin{lemma}\label{lem:sigma leq 2d-3 at most one IN in S'}
    For $\sigma (G)\leq 2(r+z)-3$, no vertex of $G$ has more than one in-neighbour in $S'$. 
\end{lemma}
\begin{proof}
Suppose that $\sigma (G)\leq 2(r+z)-3$ and there is a vertex $u$ with $|N^-(u) \cap S'| \geq 2$. By Lemma~\ref{sigma geq d-1} it would then follow that $\sigma (G)\geq 2(r+z-1)$, a contradiction.
\end{proof}

\begin{corollary}\label{cor:main results}
The irregularity of a non-totally regular $(r,z,k;+2)$-graph lies in the range 
\[ \sigma (G)\in [r+z-1,r+z+2] \cup [2(r+z)-2,2(r+z)].\]
\end{corollary}
\begin{proof}
Suppose for a contradiction that $r+z+3 \leq \sigma (G)\leq 2(r+z)-3$ and fix $v' \in S'$. By Lemma~\ref{S_2' empty}, every vertex in $S'$ has surplus one. By Corollary~\ref{no v' is an outlier}, $v'$ is not an outlier, so every vertex of $G$ is contained once in $T_{-2}(v')$. Also $S'$ is independent by Corollary~\ref{cor:S' independent}, so $S'-\{ v'\} \subset N^{-2}(v')$. By Lemma~\ref{lem:sigma leq 2d-3 at most one IN in S'} each vertex $w$ in $N^-(v')$ has at most one vertex of $S'$ in $N^-(w)$. As there are $r+z+1$ in-neighbours of $v'$ and every vertex in $S'$ has surplus one, it follows that $\sigma (G)\leq r+z+2$, a contradiction.
\end{proof}

If $\sigma (G)\in [r+z-1,r+z+2] $ we will say that $G$ has \emph{medium irregularity} and if $\sigma (G)\in [2(r+z)-2,2(r+z)]$ then $G$ has \emph{high irregularity}. For small $r$ and $z$ the intervals in Corollary~\ref{cor:main results} can overlap. In the next section we examine the structure of graphs with high irregularity further.

\section{High irregularity}\label{sec:high irr}

In this section we investigate the structure of $(r,z,2;+2)$-graphs with high irregularity.

\begin{theorem}\label{thm:2(r+z)}
    If $r \geq 3$, $\sigma (G) < 2(r+z)$. 
\end{theorem}
\begin{proof}    
    Suppose first that $\sigma (G) = 2(r+z)$. Then we must have equality throughout Inequality~\ref{eqn:S,S'}, i.e. $\tilde{S} = O(N^+(u))$ and $\tilde{S'} = N^+(O(u))$. In particular, this implies that the set of outliers in $G$ coincides with $S$, as every vertex is an out-neighbour of some vertex. Therefore, we have $N^+(v) \subset S'$ for all $v \in S$. Let $\{ v_1,v_2\} $ be an outlier set in $G$, where $v_1,v_2 \in S$. If $r \geq 3$, then $v_1$ has at least three undirected neighbours $z_1,z_2,z_3$ in $S'$. Let $O(v_1) = \{ v_3,v_4\} $, where $v_3,v_4 \in S$ (note we could have $v_2 \in \{ v_3,v_4\} $, but certainly $v_1 \not \in \{ v_3,v_4\} $). Then one of $N^+(v_3),N^+(v_4)$, say $N^+(v_3)$, must contain at least two of $z_1,z_2,z_3$, say $z_1,z_2$. However, this implies that $v_3$ has two different mixed paths to $v_1$, violating $2$-geodecity. 
\end{proof}

\begin{theorem}
    If $r \geq 3$, $\sigma (G) < 2(r+z)-1$. If $r \geq 4$, then $\sigma (G) < 2(r+z)-2$.
\end{theorem}
\begin{proof}
    Set $\{ w_1,w_2\} $ to be an arbitrary outlier set of $G$. If $\sigma (G) = 2(r+z)-1$, then at most one vertex of $N^+(w_1) \cup N^+(w_2)$ does not lie in $\tilde{S'}$. Hence we can suppose that $N^+(w_1) \subset S'$ and the previous argument follows through for $r \geq 3$. 
    
    Finally suppose that $\sigma (G) = 2(r+z)-2$. Then one of $N^+(w_1),N^+(w_2)$ has at most one vertex not in $S'$. Hence if $r \geq 4$, we can again assume that $N^+(w_1)$ has at least three undirected neighbours in $S'$ and we can repeat the same argument. 
\end{proof}

\begin{corollary}
    No mixed graphs with $r \geq 4$ and excess $\epsilon = 2$ have high irregularity.
\end{corollary}

We now investigate further the case $\sigma = 2(r+z)$ for $r \in \{ 0,2\} $ (recall that $r = 1$ is not of interest). Suppose now that there is a vertex $v' \in S_2'$. Recall that by Lemma~\ref{S_2' empty} we have $S \subseteq N^-(v')$. In particular, $S$ is an independent set, and any vertex of $N^-(v')-S$ has no in-neighbour in $S$. By Lemma~\ref{sigma geq d-1} no vertex of $S'$ lies in $N^-(v')$. 

\begin{lemma}\label{lem:psi+ for N-v',v' in S2'}
If $w \in N^-(v')-S$, then $\psi ^+(w) = 2$. Also $6-2r +\sum_{v \in S}\psi ^+(v) =  2|S|.$
\end{lemma}
\begin{proof}
Suppose that $w \in N^-(v')$, but $w \not \in S$. By Theorem~\ref{thm:2(r+z)}, $w$ is not an outlier, so $|T_{-2}(w)| = n$. As $\psi ^-(w) = 0$, we have 
\[ M(r,z,2)+2 = |T_{-2}(w)| = M(r,z,2)+\psi^+(w), \]
so $\psi ^+(w) = 2$ for each such vertex.

Let $v \in S$. As $N^-(v) \cap S = \emptyset $, we have exactly \[ |T_{-2}(v)| = M(r,z,2)-\sigma ^-(v)(r+z+1)+\psi ^+(v).\]
Therefore $v$ is the outlier of \[ W(v) = M(r,z,2)+2- (M(r,z,2)-\sigma ^-(v)(r+z+1)+\psi ^+(v)) = 2+\sigma ^-(v)(r+z+1)-\psi ^+(v)\] vertices. As every vertex has two outliers, when we sum this expression over all of $S$ we obtain
\[ 2(M(r,z,2)+2) = 2|S|+\sigma (G)(r+z+1)-\sum _{v \in S}\psi ^+(v).\] Simplifying and using $\sigma (G) = 2(r+z)$ yields \[ 6-2r +\sum_{v \in S}\psi ^+(v) =  2|S|. \]
\end{proof}

\begin{theorem}
    If $r = 2$, then $S_2' = \emptyset $.
\end{theorem}
\begin{proof}
    By Lemma~\ref{lem:psi+ for N-v',v' in S2'} if $r = 2$ we have $\sum_{v \in S}\psi ^+(v) =  2|S|-2$. However, $N^+(v) \subset S'$, and in particular $U(v) \subset S'$, for each $v \in S$, so that $\psi ^+(v) \geq 2$ for each $v \in S$, a contradiction.
\end{proof}

\section{Mixed graphs with larger excess}\label{sec:mixed}

In this section we consider the more general class of non-totally regular $2$-geodetic mixed graphs with excess at most $r+z-1$. Hence all graphs under consideration are out-regular. We show that if the undirected degree $r$ is large, then the graph must be totally regular. We continue to use the notation $S$, $S'$, deficiency $\sigma ^-$ and surplus $\sigma ^+$ from Section~\ref{General results}. The following relations can be seen to hold by the argument of Section~\ref{General results}. 

\begin{lemma}\label{lem:mixedoutliers}
    For any vertex $u$, a vertex $v \in S$ appears at least $\sigma ^-(v)$ times in $O(N^+(u))$ and a vertex $v' \in S'$ appears at least $\sigma ^+(v')$ times in $N^+(O(u))$. 
\end{lemma}

\begin{lemma}\label{lem:mixedlemma}
For a vertex $v' \in S'$ with surplus $\sigma ^+(v')$, \[ \psi ^-(v') \geq \sigma ^+(v')(r+z+1)-\epsilon .\] Hence, if $\sigma ^+ = \max \{ \sigma ^+(v'):v' \in S'\} $, then \[ \sigma (G) \geq \sigma ^+(r+z+1)-\epsilon \geq r+z+1-\epsilon .\]
\end{lemma}


\begin{theorem}\label{thm:mixed main result}
The irregularity of $G$ is bounded above by $\sigma (G)\leq \epsilon ^2+\epsilon z$.  
\end{theorem}
\begin{proof}
Suppose that $\sigma (G) \geq \epsilon ^2+\epsilon z+1$. Fix an outlier set $O(u) = \{ w_1,w_2,\dots ,w_{\epsilon }\} $. Then by Lemma~\ref{lem:mixedoutliers} and the Pigeonhole Principle at least one member of $O(u)$, say $w_1$, has at least $\epsilon +1$ undirected neighbours $z_1,z_2,\dots, z_{\epsilon +1}$ in $S'$, and these are distinct by $2$-geodecity. There must be an outlier set not containing $w_1$, for example $O(w_1)$ itself; denote this outlier set by $O(w') = \{ w_1',\dots ,w_{\epsilon }'\} $ and consider the set $N^+(O(w'))$. By another application of the Pigeonhole Principle, there is a vertex $w'' \in O(w')$ and two vertices $z',z'' \in \{ z_1,z_2,\dots, z_{\epsilon +1}\} $, such that $z',z'' \in N^+(w'')$. However, this implies the existence of at least two distinct mixed paths from $w''$ to $w_1$, violating $2$-geodecity. 
\end{proof}

    \begin{corollary}
        If $r \geq \epsilon ^2+\epsilon z + \epsilon -z$, then any $(r,z,2;+\epsilon )$-graph is totally regular.
    \end{corollary}
    \begin{proof}
        Note that if the inequality in the statement holds, then $\epsilon \leq r+z-1$ and the subgraph induced by $E(G)$ is regular. From Lemma~\ref{lem:mixedlemma} we have the lower bound $\sigma (G)\geq r+z+1-\epsilon $ and from Theorem~\ref{thm:mixed main result} the upper bound $\sigma (G)\leq \epsilon ^2+\epsilon z$. These inequalities cannot both hold if $r \geq \epsilon ^2+\epsilon z + \epsilon -z$.
    \end{proof}

\section*{Acknowledgements}
The author thanks Jozef \v{S}ir\'{a}\v{n} and Grahame Erskine for discussions of this material. This research was funded by EPSRC grant [EP/W522338/1]. Some of the material on connectivity appeared in the PhD thesis of the author.


\end{document}